\documentclass[11pt,reqno]{amsart}

\usepackage[T1]{fontenc}
\usepackage{amsmath,amssymb,mathtools}
\usepackage{booktabs}
\usepackage[expansion=false]{microtype}
\usepackage[hyphens]{url}
\usepackage{hyperref}
\hypersetup{colorlinks=true,linkcolor=blue,citecolor=blue,urlcolor=blue,
  pdfauthor={Hua Li},
  pdftitle={Counterexamples to Rouse's generalized Lehmer conjecture}}
\theoremstyle{plain}
\newtheorem{theorem}{Theorem}[section]
\newtheorem{lemma}[theorem]{Lemma}
\newtheorem{proposition}[theorem]{Proposition}
\newtheorem{corollary}[theorem]{Corollary}
\theoremstyle{definition}
\newtheorem{conjecture}[theorem]{Conjecture}

\theoremstyle{remark}
\newtheorem{remark}[theorem]{Remark}
\newcommand{\Z}{\mathbb Z}
\newcommand{\Q}{\mathbb Q}
\newcommand{\C}{\mathbb C}
\numberwithin{equation}{section}
\allowdisplaybreaks[2]
\usepackage[letterpaper,textwidth=382pt,textheight=592pt,centering,headheight=13pt,headsep=14pt]{geometry}

\newcommand{\F}{\mathbb F}
\newcommand{\Tr}{\operatorname{Tr}}

\newcommand{\SL}{\operatorname{SL}}
\newcommand{\leg}[2]{\left(\frac{#1}{#2}\right)}

\newcommand{\Lset}{\mathcal L}
\newcommand{\Jset}{\mathcal J}
\begin{document}
\title[Counterexamples to Rouse's generalized Lehmer conjecture]{Counterexamples to Rouse's\\ generalized Lehmer conjecture}
\author{Hua Li}
\address{Mathematical Research Center, Shandong University, Jinan, Shandong 250100, China}
\email{huali@mail.sdu.edu.cn}
\begin{abstract}
Let $t_k(m,N)$ denote the trace of $T_m$ on $S_k(\Gamma_0(N))$.
For a positive nonsquare $m$ coprime to $N$, Rouse conjectured
that $t_k(m,N)\ne0$ for $k=12$ and for every even $k\ge16$.
We disprove this conjecture in weight $12$ at the prime index
$m=5843$. We construct a set of primes of relative natural
density $2^{-141}$ such that $t_{12}(5843,N)=0$ for every
$N>1$ whose prime divisors belong to this set.
For every prime $p$, we also obtain the formula
\[
 \tau(p)=1+\lim_{x\to\infty}\frac{1}{\pi(x)}
 \sum_{\substack{\ell=4p+1\\ \ell\ {\rm prime}}}^{\lfloor x\rfloor}
 t_{12}(p,\ell),
\]
where $\tau$ is Ramanujan's tau function and $\pi(x)$ counts
the primes up to $x$.
\end{abstract}
\maketitle
\section{Introduction}

Let $q=e^{2\pi i z}$ and define Ramanujan's $\tau$-function by
\[
  \Delta(z)=q\prod_{n=1}^{\infty}(1-q^n)^{24}
           =\sum_{n=1}^{\infty}\tau(n)q^n .
\]
In 1947, D.~H.~Lehmer \cite[p.~429]{Lehmer} asked whether
$\tau(n)$ ever vanishes. The assertion that $\tau(n)\ne 0$
for every positive integer $n$ is now commonly known as
Lehmer's conjecture.

Lehmer's question admits a formulation in terms of traces of Hecke operators.
For an even integer $k\ge2$ and a positive integer $N$, let
$S_k(\Gamma_0(N))$ denote the space of cusp forms of weight $k$
and trivial character on $\Gamma_0(N)$. For a positive integer
$m$ coprime to $N$, write
\[
   t_k(m,N)=\Tr\bigl(T_m\mid S_k(\Gamma_0(N))\bigr).
\]
For $f=\sum\limits_{n=1}^{\infty}a(n)q^n\in S_k(\Gamma_0(N))$,
the Hecke operator $T_m$ acts on $f$ by
\begin{equation}\label{eq:hecke}
 [q^n]T_m f=\sum_{d\mid(m,n)}d^{k-1}a(mn/d^2).
\end{equation}
Since $S_{12}(\SL_2(\Z))=\C\Delta$, $T_m\Delta$ is a
scalar multiple of $\Delta$. Taking $n=1$ in \eqref{eq:hecke}
and using $\tau(1)=1$, we obtain
$T_m\Delta=\tau(m)\Delta$. Thus
\begin{equation}\label{eq:tau}
 t_{12}(m,1)=\tau(m).
\end{equation}
In 2006, J.~Rouse proposed the following generalization of Lehmer's conjecture.

\begin{conjecture}[{\cite[Conjecture 1.5]{Rouse}}]\label{conj:rouse}
Let $m$ and $N$ be coprime positive integers with $m$ nonsquare.
Then $t_k(m,N)\ne0$ for $k=12$ and for every even $k\ge16$.
\end{conjecture}

By \eqref{eq:tau}, \hyperref[conj:rouse]{Conjecture~\ref*{conj:rouse}} for $N=1$ and $k=12$
asserts that $\tau(m)\ne0$ for every positive nonsquare $m$.
This is equivalent to Lehmer's conjecture by the reduction to
primes \cite[Theorem 2]{Lehmer}, which follows from the
multiplicativity of $\tau$ and \hyperref[lem:lehmer]{Lemma~\ref*{lem:lehmer}}.

We disprove \hyperref[conj:rouse]{Conjecture~\ref*{conj:rouse}} in weight $12$ at higher levels,
even when both $m$ and $N$ are prime. Our counterexamples
leave Lehmer's original conjecture open.

\begin{theorem}\label{thm:main}
There exists a set $\Lset$ of primes greater than $23372$ such that
\begin{equation}\label{eq:density}
 \lim_{x\to\infty}
 \frac{\#\{\ell\le x:\ell\in\Lset\}}{\pi(x)}=2^{-141}
\end{equation}
and
\begin{equation}\label{eq:zero}
                 t_{12}(5843,N)=0
\end{equation}
for every integer $N>1$ whose prime divisors all belong to
$\Lset$. Here $\pi(x)$ denotes the number of primes up to $x$.
\end{theorem}

In particular, $t_{12}(5843,\ell^e)=0$ for every $\ell\in\Lset$
and every $e\ge1$. We define $\Lset$ by a single system of
quadratic residue conditions.

For $\ell\in\Lset$, the old and new subspaces make opposite
contributions to $t_{12}(5843,\ell)$. We prove in \hyperref[sec:one]{Section~\ref*{sec:one}} that
\begin{align}
  t_{12}(5843,1)&=938418147403589098092,\label{eq:nonzero}\\
  \Tr\bigl(T_{5843}\mid S_{12}^{\rm new}(\Gamma_0(\ell))\bigr)
    &=-1876836294807178196184
                      \qquad(\forall\ell\in\Lset).\label{eq:new}
\end{align}
By \eqref{eq:tau} and \eqref{eq:nonzero}, $\tau(5843)\ne0$.
Each of the oldforms $\Delta(z)$ and $\Delta(\ell z)$ contributes
$\tau(5843)$ to $t_{12}(5843,\ell)$. Their combined contribution
cancels the new subspace contribution in \eqref{eq:new}.

Fix $p=5843$ and put $B=\lfloor2\sqrt p\rfloor=152$.
For $0\le t\le B$, set
\[
 D_t=4p-t^2,\qquad
 P_{10}(t,p)=[X^{10}]\frac{1}{1-tX+pX^2},\qquad
 W_t=H(D_t)P_{10}(t,p).
\]
Here $[X^{10}]$ extracts the coefficient of $X^{10}$, and
$H(D)$ is the Hurwitz class number of discriminant $-D$
(see \hyperref[sec:trace]{Section~\ref*{sec:trace}}). Let $N>1$ have all its prime divisors
greater than $4p$, and let $\omega(N)$ count the distinct
prime divisors of $N$. Using the Legendre symbol, put
\[
 \varepsilon_\ell(t)=\leg{-D_t}{\ell},\qquad
 I_N(t)=\prod_{\ell\mid N}\frac{1+\varepsilon_\ell(t)}{2}.
\]
Thus $I_N(t)=1$ if $-D_t$ is a square modulo every prime
$\ell\mid N$, and $I_N(t)=0$ otherwise. Pairing the terms at
$t$ and $-t$ in the Eichler--Selberg trace formula
(\hyperref[prop:trace]{Proposition~\ref*{prop:trace}}) gives
\[
 \frac{t_{12}(p,N)}{2^{\omega(N)}}
   =-1-\frac12 I_N(0)W_0-\sum_{t=1}^{B}I_N(t)W_t.
\]

If $I_N(0)=0$, then $t_{12}(p,N)=0$ precisely when the selected
weights $W_t$ sum to $-1$. We choose their indices from
\[
 \Jset_p=\{1\le t\le B:q\mid D_t
               \text{ for some prime }q>2B=304\}.
\]
For $t\in\Jset_p$, such a prime $q_t$ divides $D_t$ exactly
once and divides no $D_j$ with $0\le j\le B$ and $j\ne t$
(\hyperref[lem:private]{Lemma~\ref*{lem:private}}). From the $118$ indices in $\Jset_p$,
we select the set $S$ listed in \eqref{eq:list}. By
\hyperref[prop:sum]{Proposition~\ref*{prop:sum}}, we have
\[
 S\subseteq\Jset_p,\qquad |S|=56,\qquad \sum_{t\in S}W_t=-1.
\]

Let $\Lset$ be the set of all primes $\ell>4p$ for which
\[
 \varepsilon_\ell(t)=
 \begin{cases}
   1 & \text{if }t\in S,\\
  -1 & \text{if }t\notin S
 \end{cases}
 \qquad(0\le t\le B).
\]
To realize these signs, take $\ell\equiv7\pmod8$ and require
\[
 \leg{q}{\ell}=
 \begin{cases}
   -1 & \text{if } q\in\{q_t:t\in S\},\\
    1 & \text{otherwise}
 \end{cases}
 \qquad\text{for every odd prime } q\mid\prod_{j=0}^{B}D_j.
\]
Since $\leg{-1}{\ell}=-1$ and $\leg{2}{\ell}=1$, each selected
$q_t$ reverses just the sign of $\varepsilon_\ell(t)$.
By \hyperref[lem:choice]{Lemma~\ref*{lem:choice}} and Dirichlet's theorem, infinitely many
primes satisfy these conditions.

If every prime divisor of $N>1$ belongs to $\Lset$, then
$I_N(0)=0$ since $0\notin S$, and $I_N(t)=1$ precisely
for $t\in S$. Hence
\[
 \frac{t_{12}(5843,N)}{2^{\omega(N)}}
    =-1-\sum_{t\in S}W_t=-1-(-1)=0.
\]

We review earlier work in \hyperref[sec:history]{Section~\ref*{sec:history}}. In
\hyperref[sec:trace]{Sections~\ref*{sec:trace}} and~\ref{sec:prescribe} we derive the trace formula
in the form needed here and show how to prescribe the elliptic
terms. The identity in \hyperref[sec:finite]{Section~\ref*{sec:finite}} then gives infinitely
many counterexamples. In \hyperref[sec:density]{Section~\ref*{sec:density}} we compute the density
of $\Lset$ from the rank of a family of square classes.
In \hyperref[sec:one]{Section~\ref*{sec:one}} we compute the new subspace contribution
and recover $\tau(p)$ by averaging $t_{12}(p,\ell)$ over prime levels.

\section{Lehmer's question and the generalized Lehmer conjecture}\label{sec:history}

\subsection{The reduction to primes}
The function $\tau$ satisfies
\begin{align}
 \tau(mn)&=\tau(m)\tau(n)
     &&\text{if }(m,n)=1,\notag\\
 \tau(p^{j+1})&=\tau(p)\tau(p^j)-p^{11}\tau(p^{j-1})
     &&\text{if }p\text{ is prime and }j\ge1.\label{eq:relations}
\end{align}
S.~Ramanujan \cite[\S18, (101)--(103)]{Ram} conjectured the
equivalent Euler product in 1916, and L.~J.~Mordell
\cite{Mordell} proved these relations in 1917.
Both relations follow by comparing coefficients of $q^n$ in
$T_m\Delta=\tau(m)\Delta$ using \eqref{eq:hecke}
\cite[\S\S4.1--4.2]{Zagier}.

Lehmer \cite[Theorem 2]{Lehmer} proved that the least $n$ for which
$\tau(n)=0$, if it exists, must be prime.

\begin{lemma}\label{lem:lehmer}
If $p$ is prime and $\tau(p^j)=0$ for some $j\ge1$, then $\tau(p)=0$.
\end{lemma}
\begin{proof}
Let $\alpha,\beta$ be the roots of $X^2-\tau(p)X+p^{11}$.
They are distinct since $4p^{11}$ is not a square.
The sequences $(\alpha^j)$ and $(\beta^j)$ both satisfy the
recurrence in \eqref{eq:relations}. Matching the initial values
$\tau(1)=1$ and $\tau(p)=\alpha+\beta$ gives
\[
              \tau(p^j)=\frac{\alpha^{j+1}-\beta^{j+1}}{\alpha-\beta}.
\]
If $\tau(p^j)=0$, then $\zeta=\alpha/\beta$ satisfies
$\zeta^{j+1}=1$. Hence
\[
              \frac{\tau(p)^2}{p^{11}}=\frac{(\alpha+\beta)^{2}}{\alpha\beta}=2+\zeta+\zeta^{-1}
\]
is a rational algebraic integer in $[0,4]$. If $p\ge5$, a nonzero
integer in this interval is a unit at $p$, whereas the quotient
on the left has odd $p$-adic valuation whenever $\tau(p)\ne0$.
Thus $\tau(p)=0$ in this case.
For $p=2,3$, the values $\tau(2)=-24$ and $\tau(3)=252$ give
nonintegral quotients, ruling out both cases.
\end{proof}

By multiplicativity, if $\tau(n)=0$, then $\tau$ vanishes
at some prime power dividing $n$. By the lemma and
\eqref{eq:tau}, Lehmer's conjecture is equivalent to the
assertion that $t_{12}(p,1)\ne0$ for every prime $p$.

At level one, $t_{12}(p,1)$ equals the sole eigenvalue $\tau(p)$
of $T_p$ since $S_{12}(\SL_2(\Z))=\C\Delta$ is one-dimensional.
For $N>1$, the space $S_{12}(\Gamma_0(N))$ has dimension at
least two, as it contains the linearly independent forms
$\Delta(z)$ and $\Delta(Nz)$. For $p\nmid N$, $t_{12}(p,N)$
is the sum of the eigenvalues of $T_p$, counted with multiplicity,
and may vanish by cancellation. In our counterexamples,
$t_{12}(5843,\ell)=0$ for $\ell\in\Lset$ because the old and
new subspaces contribute $2\tau(5843)$ and $-2\tau(5843)$,
respectively, with $\tau(5843)\ne0$ (see \hyperref[prop:one]{Proposition~\ref*{prop:one}}).

\subsection{The conjecture of Rouse}
We write $k$ for the weight denoted by $2k$ in \cite{Rouse}.
For each fixed positive nonsquare $m$ and each $k\in\{4,6,8,10,14\}$,
Rouse \cite[Theorem 1.2]{Rouse} proved that $t_k(m,\ell)=0$
for a positive proportion of primes $\ell\nmid m$.

Rouse \cite[discussion preceding Conjecture~1.5]{Rouse}
checked every positive nonsquare $m\le22$ in weight $12$ and
in each even weight from $16$ to $100$. In this range he found
no $N$ with $(m,N)=1$ and $t_k(m,N)=0$.

For each fixed positive nonsquare integer $m$, Rouse
\cite[Theorems 1.6 and 1.7]{Rouse} also proved that only
finitely many even weights $k$ admit a level $N$ with
$(m,N)=1$ and $t_k(m,N)=0$. He further showed that
\begin{equation}\label{eq:rousecount}
 \#\{0<N<x:(m,N)=1,\ \exists k\in2\Z_{>0},\ t_k(m,N)=0\}
                 \ll_m\frac{x}{\sqrt{\log x}}.
\end{equation}
Thus the exceptional levels have density zero among the positive
integers, even when the weight $k$ may vary with the level. Since
$\pi(x)\sim x/\log x=o(x/\sqrt{\log x})$, the bound in
\eqref{eq:rousecount} is consistent with a positive proportion
of exceptional prime levels, as in \eqref{eq:density}.

\subsection{Hecke operators of small index}
For the weights $k$ in \hyperref[conj:rouse]{Conjecture~\ref*{conj:rouse}}, Rouse
\cite[\S\S6--7]{Rouse} proved that $t_k(2,N)\ne0$ for every
odd $N$. Chiriac and Jorza
\cite[Theorem 1]{CJ} showed that the values $t_k(2,1)$ are pairwise
distinct as $k$ ranges over the weights for which
$S_k(\SL_2(\Z))\ne0$.

For the same weights, Chiriac, Kurzenhauser and Williams
\cite[Theorem 1]{CKW} proved that $t_k(3,1)\ne0$.
Chiriac and Williams \cite[Theorem 1]{CW} extended this result
to every level $N$ coprime to $3$.

\subsection{Coefficients of Hecke polynomials}
Let $d=\dim S_k(\Gamma_0(N))\ge1$ and write the Hecke polynomial of $T_m$ as
\begin{equation}\label{eq:charpoly}
 \det(XI-T_m)=X^d+c_1X^{d-1}+\cdots+c_d .
\end{equation}
Then $c_1=-t_k(m,N)$.

Clayton, Dai, Ni, Xue and Zummo \cite[Conjecture 5.1]{Clayton}
conjectured that at level $N=1$, for every $m\ge1$ and every even
weight $k\ge2$, one has $c_r\ne0$ for all $1\le r\le d$.
Ross and Xue \cite[Conjecture 7.1]{RX} conjectured that for all
$m,r\ge1$ and every level $N$ coprime to $m$, one has $c_r\ne0$
in weight $k=12r$ and in every even weight $k\ge12r+4$.
For $r=1$, this extends Rouse's conjecture to square indices.

\begin{corollary}\label{cor:ross}
For $r=1$, the conjecture of Ross and Xue fails at $m=5843$
in weight $12$ for every level $N$ in \hyperref[thm:main]{Theorem~\ref*{thm:main}}.
\end{corollary}
\begin{proof}
By \eqref{eq:charpoly} and \eqref{eq:zero}, the coefficient
of $X^{d-1}$ is $c_1=-t_{12}(5843,N)=0$.
\end{proof}

Cason, Jim, Medlock, Ross, Vilardi and Xue
\cite[\S7]{Cason} reported families for which
\[
   \Tr\bigl(T_m\mid S_k^{\rm new}(\Gamma_0(N))\bigr)=0.
\]
Rouse's conjecture concerns $t_k(m,N)$ on the \emph{full space}
$S_k(\Gamma_0(N))$. For instance, when $\ell\in\Lset$,
$t_{12}(5843,\ell)=0$ although the new subspace contribution
in \eqref{eq:new} is nonzero.
Nelson, Ross, Wassercug and Xue \cite[p.~2]{NRWX} recall Rouse's
conjecture, which they call the \emph{generalized Lehmer conjecture}.

\section{The Eichler--Selberg trace formula at a prime index}\label{sec:trace}

Fix a prime $p$ and an even integer $k>2$. Put
\begin{equation}\label{eq:D}
       B=\lfloor 2\sqrt p\rfloor,\qquad D_t=4p-t^2
                   \quad(-B\le t\le B).
\end{equation}
Define the polynomials $P_j(t,p)$ by
\begin{equation}\label{eq:P}
        \frac{1}{1-tX+pX^2}=\sum_{j=0}^\infty P_j(t,p)X^j.
\end{equation}
Thus $P_0=1$, $P_1=t$, and $P_j=tP_{j-1}-pP_{j-2}$ for
$j\ge2$. In particular, $P_j(-t,p)=(-1)^jP_j(t,p)$.

For $D>0$, the Hurwitz class number $H(D)$ counts proper
equivalence classes of positive definite integral binary
quadratic forms of discriminant $-D$, including imprimitive
forms. Each class represented by $Q$ is counted with weight
$2/|\operatorname{Aut}_{\SL_2(\Z)}Q|$. In particular, $H(3)=1/3$
and $H(4)=1/2$. We set $H(x)=0$ if $x>0$ and $-x$ is not
an integral discriminant.

Let $N$ be a positive integer such that every prime divisor
of $N$ exceeds $4p$. We allow $N=1$.
For each prime $\ell\mid N$, write
$\varepsilon_\ell(t)=\leg{-D_t}{\ell}$, where
$\leg{\cdot}{\ell}$ denotes the Legendre symbol. Define
\begin{equation}\label{eq:I}
          I_N(t)=\prod_{\ell\mid N}\frac{1+\varepsilon_\ell(t)}{2}.
\end{equation}
Since $0<D_t\le4p<\ell$, each factor is either $0$ or $1$.
Thus $I_N(t)=1$ precisely when $-D_t$ is a square modulo every
prime divisor of $N$. The empty product gives $I_1(t)=1$.
Write $\omega(N)$ for the number of distinct prime divisors
of $N$.

\begin{proposition}\label{prop:trace}
Under these hypotheses,
\begin{equation}\label{eq:trace}
\begin{aligned}
  \frac{t_k(p,N)}{2^{\omega(N)}}
   ={}&-1-\frac12 I_N(0)H(4p)P_{k-2}(0,p)\\
      &-\sum_{t=1}^B I_N(t)H(D_t)P_{k-2}(t,p).
\end{aligned}
\end{equation}
In particular, $t_k(p,N)/2^{\omega(N)}$ depends on $N$ only
through its prime divisors.
\end{proposition}

\begin{proof}
Since every prime divisor of $N$ exceeds $4p$, we have
$(N,p)=(N,p-1)=1$. Let $\mu$ denote the M\"obius function and
$\varphi$ Euler's totient function. For positive integers $a,d$
with $ad=p$, put
\[
 \Phi_N(a,d)=\sum_{\substack{rs=N\\(r,s)\mid(N,a-d)}}\varphi((r,s)),
 \qquad
 \sigma_{1,N}(p)=\sum_{\substack{b\mid p\\(b,N)=1}}\frac{p}{b},
\]
where the first sum runs over ordered factorizations $rs=N$.
Let $\delta_{k,2}$ equal $1$ if $k=2$ and $0$ otherwise. Put
\[
 \varphi_1(n)=n\prod_{\ell\mid n}\left(1+\frac1\ell\right),
 \qquad f_t(X)=X^2-tX+p,
\]
where the product runs over the distinct prime divisors of $n$.
For $-B\le t\le B$ and $u\mid N$ with $u^2\mid D_t$, define
\[
\begin{aligned}
 S_N(u,t,p)&=\{x\in(\Z/N\Z)^\times:f_t(x)\equiv0\pmod{Nu}\},\\
 B_N(u,t,p)&=\frac{\varphi_1(N)}{\varphi_1(N/u)}\,\#S_N(u,t,p),\\
 C_N(u,t,p)&=\sum_{v\mid u}\mu(v)B_N(u/v,t,p).
\end{aligned}
\]
To see that $S_N(u,t,p)$ is well defined, suppose that
$Nu\mid f_t(x)$. Since $u\mid N$, we have $u^2\mid f_t(x)$.
As $u^2\mid D_t$, it follows that
$(2x-t)^2=4f_t(x)-D_t\equiv0\pmod{u^2}$.
Thus $u\mid 2x-t$, and for every $h\in\Z$ we have
\[
 f_t(x+hN)-f_t(x)=hN(2x-t)+h^2N^2\equiv0\pmod{Nu}.
\]
Hence the condition $Nu\mid f_t(x)$ depends only on $x\bmod N$.

For $u\mid N$ with $u^2\nmid D_t$, set $C_N(u,t,p)=0$.
For even $k\ge2$, Popa's Eichler--Selberg trace formula
\cite[Theorem 3 and (2.18)]{Popa} with $n=p$ and the trivial
character modulo $N$ reads
\begin{equation}\label{eq:tk}
\begin{aligned}
 t_k(p,N)={}&-\frac12\sum_{t^2\le4p}P_{k-2}(t,p)
       \sum_{u\mid N}H\!\left(\frac{4p-t^2}{u^2}\right)C_N(u,t,p)\\
 &-\frac12\sum_{ad=p}\min\{a,d\}^{k-1}\Phi_N(a,d)
   +\delta_{k,2}\,\sigma_{1,N}(p).
\end{aligned}
\end{equation}
Our convention for $C_N(u,t,p)$ when $u^2\nmid D_t$ does not
affect the formula, since then $H(D_t/u^2)=0$.

Since $p$ is prime, $4p$ is not a square. Thus $t^2\le4p$ is
equivalent to $-B\le t\le B$, and $4p-t^2=D_t>0$. For each
such $t$, the sum over $u$ in the first term of \eqref{eq:tk}
satisfies
\[
 \sum_{u\mid N}H\!\left(\frac{4p-t^2}{u^2}\right)C_N(u,t,p)
 =\sum_{\substack{u\mid N\\u^2\mid D_t}}
       H\!\left(\frac{D_t}{u^2}\right)C_N(u,t,p).
\]

Since $k>2$, the correction term
$\delta_{k,2}\,\sigma_{1,N}(p)$ in \eqref{eq:tk} vanishes.
We therefore obtain
\begin{equation}\label{eq:popa}
\begin{aligned}
 t_k(p,N)={}&-\frac12\sum_{t=-B}^B P_{k-2}(t,p)
       \sum_{\substack{u\mid N\\u^2\mid D_t}}
                 H(D_t/u^2)C_N(u,t,p)\\
          &-\frac12\sum_{ad=p}\min\{a,d\}^{k-1}\Phi_N(a,d).
\end{aligned}
\end{equation}

We first evaluate the sum over $u$ in \eqref{eq:popa}.
Fix $t$ with $-B\le t\le B$. If $u>1$ divides $N$, choose a
prime $\ell\mid u$. Then $\ell\mid N$, so
\[
 0<D_t=4p-t^2\le 4p<\ell\le u<u^2.
\]
Thus $u^2\nmid D_t$. The only admissible divisor is $u=1$, and
\[
 \sum_{\substack{u\mid N\\u^2\mid D_t}}
       H(D_t/u^2)C_N(u,t,p)=H(D_t)C_N(1,t,p).
\]
For $u=1$, the sum defining $C_N$ has just one term, with
$v=1$ and $\mu(1)=1$. The quotient in $B_N$ is $\varphi_1(N)/\varphi_1(N)=1$.
Hence
\begin{equation}\label{eq:root}
\begin{aligned}
 C_N(1,t,p)&=B_N(1,t,p)=\#S_N(1,t,p)\\
            &=\#\{x\in(\Z/N\Z)^\times:x^2-tx+p\equiv0\pmod N\}.
\end{aligned}
\end{equation}

For $N=1$, the set in \eqref{eq:root} consists of the unique
residue class modulo $1$. For $N>1$, let $\ell^e\Vert N$.
Since $\ell>4p$, the prime $\ell$ is odd
and divides neither $p$ nor $D_t$. The map $x\mapsto 2x-t$
is a bijection modulo $\ell$, and
\[
 f_t(x)\equiv0\pmod\ell
 \quad\Longleftrightarrow\quad
 (2x-t)^2\equiv-D_t\pmod\ell.
\]
Thus $f_t$ has $1+\leg{-D_t}{\ell}=1+\varepsilon_\ell(t)$
roots modulo $\ell$. Each root is nonzero since $f_t(0)=p$.
At each root $x$ we have
\[
 f_t'(x)^2=(2x-t)^2\equiv-D_t\not\equiv0\pmod\ell.
\]
By Hensel's lemma, each root lifts uniquely to a root modulo
$\ell^e$, which is again a unit. Applying the Chinese remainder
theorem to \eqref{eq:root} and using \eqref{eq:I}, we obtain
\[
 C_N(1,t,p)=\prod_{\ell\mid N}(1+\varepsilon_\ell(t))
           =2^{\omega(N)}I_N(t).
\]
This identity also holds for $N=1$ by the empty product convention.

We now evaluate the sum over $ad=p$ in \eqref{eq:popa}.
The only ordered pairs $(a,d)$ are $(1,p)$ and $(p,1)$.
In both cases $(N,a-d)=(N,p-1)=1$, so the condition
$(r,s)\mid(N,a-d)$ in $\Phi_N(a,d)$ reduces to $(r,s)=1$.
Each such pair contributes $\varphi(1)=1$. To form an ordered
pair of coprime factors $rs=N$, we assign each prime power
$\ell^e\Vert N$ to either $r$ or $s$. These choices are independent,
so
\[
 \Phi_N(1,p)=\Phi_N(p,1)
   =\sum_{\substack{rs=N\\(r,s)=1}}1=2^{\omega(N)}.
\]
Since $\min\{a,d\}=1$ for both factorizations of $p$, the second
term of \eqref{eq:popa} is
\[
\begin{aligned}
 -\frac12\sum_{ad=p}\min\{a,d\}^{k-1}\Phi_N(a,d)
 &=-\frac12\bigl(\Phi_N(1,p)+\Phi_N(p,1)\bigr)\\
 &=-2^{\omega(N)}.
\end{aligned}
\]

Substituting these evaluations into \eqref{eq:popa} and dividing
by $2^{\omega(N)}$ gives
\[
 \frac{t_k(p,N)}{2^{\omega(N)}}
 =-1-\frac12\sum_{t=-B}^B I_N(t)H(D_t)P_{k-2}(t,p).
\]
Since $D_{-t}=D_t$, we have $I_N(-t)=I_N(t)$. Also,
$P_{k-2}(-t,p)=P_{k-2}(t,p)$ by \eqref{eq:P}, since $k$ is even.
Thus the terms at $t$ and $-t$ are equal for $1\le t\le B$.
Each pair contributes $-I_N(t)H(D_t)P_{k-2}(t,p)$, while the
unpaired term at $t=0$ contributes
$-\frac12 I_N(0)H(4p)P_{k-2}(0,p)$. This proves \eqref{eq:trace}.
The level $N$ enters the right-hand side only through $I_N(t)$.
By \eqref{eq:I}, these factors depend only on the set of prime
divisors of $N$.
\end{proof}

\section{Prescribing the elliptic terms}\label{sec:prescribe}

Let $p$ be a prime and let $k>2$ be even. With $B$ and $D_t$ as in \eqref{eq:D}, put
\[
 \Jset_p=\{1\le t\le B:q\mid D_t\text{ for some prime }q>2B\}.
\]
For $t\in\Jset_p$, such a prime $q_t$ is unique and divides
$D_t$ exactly once, since $q_t>2B>2\sqrt p$ and $D_t\le4p$.

\begin{lemma}\label{lem:private}
If $t\in\Jset_p$ and $0\le s\le B$ with $s\ne t$, then
$q_t\nmid D_s$.
\end{lemma}
\begin{proof}
Otherwise $q_t$ would divide $D_s-D_t=(t-s)(t+s)$. This
is impossible since both factors are nonzero and have
absolute value at most $2B<q_t$.
\end{proof}

\begin{lemma}\label{lem:choice}
Let $S\subseteq\Jset_p$. There is a reduced residue class
modulo
\begin{equation}\label{eq:modulus}
       M=8\prod_{\substack{q\ {\rm odd\ prime}\\
                      q\mid\prod_{t=0}^B D_t}}q
\end{equation}
such that, for every prime $\ell>4p$ in this class,
\begin{equation}\label{eq:signs}
 \leg{-D_t}{\ell}=
 \begin{cases}
  1 & \text{if }t\in S,\\
 -1 & \text{if }t\notin S
 \end{cases}
 \qquad(0\le t\le B).
\end{equation}
In particular, the symbol at $t=0$ is $-1$.
\end{lemma}
\begin{proof}
We first determine which values of $\leg{q}{\ell}$ will give
the signs in \eqref{eq:signs}. Let $\ell>4p$ be a prime with
$\ell\equiv7\pmod8$. By the supplementary laws of quadratic
reciprocity,
\[
 \leg{-1}{\ell}=(-1)^{(\ell-1)/2}=-1,\qquad
 \leg{2}{\ell}=(-1)^{(\ell^2-1)/8}=1.
\]
Write $v_q(n)$ for the exponent of the prime $q$ in $n$.
By \eqref{eq:modulus}, every odd prime divisor of $D_t$ divides
$M$. Thus for $0\le t\le B$ we have
\[
\begin{aligned}
 \leg{-D_t}{\ell}
 &=\leg{-1}{\ell}\leg{2}{\ell}^{v_2(D_t)}
   \prod_{\substack{q\mid M\\q\ {\rm odd\ prime}}}
             \leg{q}{\ell}^{v_q(D_t)}\\
 &=-\prod_{\substack{q\mid M\\q\ {\rm odd\ prime}}}
             \leg{q}{\ell}^{v_q(D_t)}.
\end{aligned}
\]

For each $s\in S$, the prime $q_s$ divides $D_s$ exactly once.
By \hyperref[lem:private]{Lemma~\ref*{lem:private}}, it divides no other $D_t$ in this range.
In particular, the $q_s$ are distinct, and
\[
 v_{q_s}(D_t)=
 \begin{cases}
  1 & \text{if }t=s,\\
  0 & \text{if }t\ne s.
 \end{cases}
\]
We therefore prescribe, for each odd prime $q\mid M$,
\[
 \leg{q}{\ell}=e_q,\qquad
 e_q=\begin{cases}
       -1 & \text{if }q=q_s\text{ for some }s\in S,\\
        1 & \text{otherwise}.
      \end{cases}
\]

By \hyperref[lem:private]{Lemma~\ref*{lem:private}} and the fact that $q_s^2\nmid D_s$,
we have
\[
 \sum_{s\in S}v_{q_s}(D_t)
 =\begin{cases}
    1 & \text{if }t\in S,\\
    0 & \text{if }t\notin S.
   \end{cases}
\]
With these prescribed signs,
\[
 \leg{-D_t}{\ell}
 =-(-1)^{\sum_{s\in S}v_{q_s}(D_t)}
 =\begin{cases}
    1 & \text{if }t\in S,\\
   -1 & \text{if }t\notin S.
  \end{cases}
\]
In particular, since $0\notin S$, we have
$\leg{-4p}{\ell}=-1$.

It remains to realize all the prescribed signs in a single
reduced residue class modulo $M$. Each odd prime $q\mid M$
satisfies $q\le4p<\ell$. Since $\ell\equiv3\pmod4$, the integer
$(\ell-1)/2$ is odd. Quadratic reciprocity gives
\[
 \leg{q}{\ell}
 =(-1)^{\frac{q-1}{2}\frac{\ell-1}{2}}\leg{\ell}{q}
 =(-1)^{(q-1)/2}\leg{\ell}{q}.
\]
Accordingly, for each such $q$ we choose $a_q\not\equiv0\pmod q$
satisfying
\[
 \leg{a_q}{q}=(-1)^{(q-1)/2}e_q.
\]
Such a choice is possible because each nonzero square modulo $q$
has exactly two square roots. Hence among the $q-1$ nonzero
classes modulo $q$, exactly $(q-1)/2$ give each sign.

By the Chinese remainder
theorem, the congruences
\[
 a\equiv7\pmod8,\qquad
 a\equiv a_q\pmod q\quad\text{for every odd prime }q\mid M
\]
determine a unique class $a\bmod M$. It is reduced since $a$
is odd and no odd prime dividing $M$ divides $a$.
Let $\ell>4p$ be any prime in this class. Then
$\ell\equiv7\pmod8$ and $\ell\equiv a_q\pmod q$ for every
odd prime $q\mid M$. For each such $q$, we obtain
\[
\begin{aligned}
 \leg{q}{\ell}
 &=(-1)^{(q-1)/2}\leg{\ell}{q}
  =(-1)^{(q-1)/2}\leg{a_q}{q}\\
 &=(-1)^{(q-1)/2}(-1)^{(q-1)/2}e_q
 =(-1)^{q-1}e_q=e_q.
\end{aligned}
\]
Thus every such prime satisfies \eqref{eq:signs}.
\end{proof}

We may therefore prescribe the signs $\leg{-D_t}{\ell}$
independently for $t\in\Jset_p$.
Let $\Lset_p(S)$ be the set of \emph{all} primes $\ell>4p$
satisfying \eqref{eq:signs}. By \hyperref[lem:choice]{Lemma~\ref*{lem:choice}} and Dirichlet's
theorem on primes in arithmetic progressions \cite{Dav}, this
set is infinite.

\begin{proposition}\label{prop:criterion}
If $S\subseteq\Jset_p$ satisfies
\begin{equation}\label{eq:target}
           \sum_{t\in S}H(4p-t^2)P_{k-2}(t,p)=-1,
\end{equation}
then $t_k(p,N)=0$ for every $N>1$ whose prime divisors all
belong to $\Lset_p(S)$.
\end{proposition}
\begin{proof}
Let $N>1$ be an integer whose prime divisors all belong to
$\Lset_p(S)$. Since each of these primes exceeds $4p$, we may
apply \hyperref[prop:trace]{Proposition~\ref*{prop:trace}}. For each prime $\ell\mid N$ and each
$0\le t\le B$, the defining condition
\eqref{eq:signs} for $\Lset_p(S)$ gives
\[
 \frac{1+\varepsilon_\ell(t)}{2}
 =\frac12\left(1+\leg{-D_t}{\ell}\right)
 =\begin{cases}
    1 & \text{if }t\in S,\\
    0 & \text{if }t\notin S.
  \end{cases}
\]
Since $N>1$, the product in \eqref{eq:I} has at least one
factor. For fixed $t$, all its factors have the same value.
Hence
\[
 I_N(t)=\prod_{\ell\mid N}\frac{1+\varepsilon_\ell(t)}{2}
 =\begin{cases}
    1 & \text{if }t\in S,\\
    0 & \text{if }t\notin S.
  \end{cases}
\]
In particular, $I_N(0)=0$ since
$S\subseteq\Jset_p\subseteq\{1,\ldots,B\}$. Thus the term
at $t=0$ in \eqref{eq:trace} vanishes, and only the indices
$t\in S$ contribute to the sum over $1\le t\le B$. Substituting
these values of $I_N(t)$ into \eqref{eq:trace} and using
$D_t=4p-t^2$, we obtain
\[
\begin{aligned}
 \frac{t_k(p,N)}{2^{\omega(N)}}
 &=-1-\frac12 I_N(0)H(4p)P_{k-2}(0,p)
      -\sum_{t=1}^B I_N(t)H(D_t)P_{k-2}(t,p)\\
 &=-1-\sum_{t\in S}H(4p-t^2)P_{k-2}(t,p)\\
 &=-1-(-1)=0,
\end{aligned}
\]
where the last line follows from \eqref{eq:target}.
Therefore $t_k(p,N)=0$.
\end{proof}

\section{The construction of \texorpdfstring{$S$}{S}}\label{sec:finite}

To apply \hyperref[prop:criterion]{Proposition~\ref*{prop:criterion}} in weight $12$, it suffices to
find a prime $p$ and a subset $S\subseteq\Jset_p$ such that
\[
 \sum_{t\in S} H(4p-t^2)P_{10}(t,p)=-1.
\]
By \hyperref[lem:choice]{Lemma~\ref*{lem:choice}}, each index in $\Jset_p$ can be included
or omitted independently. Thus a prime $p$ gives
$2^{|\Jset_p|}$ candidate subsets, though some may have the
same sum. We looked for primes with large $|\Jset_p|$.
For example, increasing $p$ from $5807$ to $5843$ leaves
$B=152$ unchanged but increases $|\Jset_p|$ from $109$ to
$118$. This multiplies the number of candidates by
$2^{118-109}=512$.

We take $p=5843$ and write $D_t=23372-t^2$, $H_t=H(D_t)$
and $W_t=H_tP_{10}(t,p)$. By \eqref{eq:P},
\begin{equation}\label{eq:poly}
 P_{10}(t,p)=t^{10}-9pt^8+28p^2t^6-35p^3t^4+15p^4t^2-p^5.
\end{equation}

\subsection*{Search strategy}
\textbf{ChatGPT (GPT-6.3 Astra Ultra)} found $S$ as follows.
The program randomly split the $118$ indices into two groups
of $59$. Each group has
\[
 \sum_{j=1}^{4}\binom{59}{j}
 =\binom{59}{1}+\binom{59}{2}+\binom{59}{3}+\binom{59}{4}
 =489405
\]
subsets of size one to four. From each group the program sampled
eight lists, each containing $489000$ distinct subsets. It then
interleaved the lists from the two groups.

To shift the target from $-1$ to $0$, the program chose integers
$b_1,\ldots,b_{15}$ at random and set
$b_{16}=1-\sum\limits_{i=1}^{15}b_i$.
It assigned each subset $A$ in list $i$ the value
$b_i+\sum\limits_{t\in A}W_t$.

Three rounds of pairwise merging reduced the $16$ lists to
two. In round $j$ the program combined entries from adjacent
lists by the rule
\[
 (A,x),(C,y)\longmapsto
 \left(A\cup C,\frac{x+y}{h_j}\right)
 \quad\text{if } A\cap C=\varnothing
 \quad\text{and}\quad x+y\equiv0\pmod{h_j}.
\]
It used $(h_1,h_2,h_3)=(468091,260111,44987)$ and kept at
most $489000$ entries per list.

For each entry $(A,x)$ in the first of the two remaining lists,
the program searched the second list for an entry $(C,y)$ with
$y=-x$ and $A\cap C=\varnothing$. Since $A$ and $C$ are disjoint,
each index in $A\cup C$ contributes exactly once. Multiplying $x+y$ by
$h_1h_2h_3$ recovers the sum of the sixteen shifted values. Hence
\[
 \sum_{t\in A\cup C}W_t
 =h_1h_2h_3(x+y)-\sum_{i=1}^{16}b_i
 =0-1=-1.
\]
Thus the union $A\cup C$ satisfies \eqref{eq:target} for $k=12$.

\subsection*{The set of 56 indices}
With random seed $2$ the program found three solutions of
sizes $61,62,62$. With seed $3$ it found five of sizes
$62,56,60,62,63$. Let $S$ be the smallest of these eight sets,
the second one from the run with seed $3$. The four columns
headed $t$ in \eqref{eq:list} give its elements. For each
$t\in S$ we also list the prime $q_t>304$ dividing $D_t$ and
the class number $H_t$. The proof of \hyperref[prop:sum]{Proposition~\ref*{prop:sum}} below
verifies this choice of $S$ independently of the search.
\begin{equation}\label{eq:list}
\renewcommand{\arraystretch}{1.08}
\setlength{\arraycolsep}{4.5pt}
\begin{array}{rrr|rrr|rrr|rrr}
t&q_t&H_t&t&q_t&H_t&t&q_t&H_t&t&q_t&H_t\\\hline
3&383&30&40&5443&36&74&2237&26&110&1409&20\\
4&5839&74&43&21523&25&75&17747&27&112&2707&28\\
6&2917&110&45&21347&33&77&17443&27&117&421&18\\
8&5827&60&46&2657&32&78&2161&76&122&1061&18\\
10&2909&26&49&313&30&79&463&18&123&8243&21\\
11&23251&29&50&2609&28&80&4243&36&126&937&56\\
13&23203&19&51&20771&41&88&3907&28&127&7243&13\\
14&2897&68&52&5167&66&95&14347&13&128&1747&20\\
17&563&14&53&20563&13&96&3539&92&130&809&12\\
22&2861&38&54&2557&70&99&331&58&132&1487&74\\
27&22643&55&55&20347&25&102&1621&42&144&659&44\\
31&307&30&57&20123&43&103&12763&15&148&367&18\\
33&22283&47&65&467&16&107&11923&13&149&1171&7\\
35&22147&27&73&18043&15&108&2927&62&151&571&5
\end{array}
\end{equation}

\begin{proposition}\label{prop:sum}
The set $S$ in \eqref{eq:list} satisfies
\[
              S\subseteq\Jset_{5843},\qquad
              \sum_{t\in S}W_t=-1.
\]
\end{proposition}

\begin{proof}
The following Python code checks $S\subseteq\Jset_p$ and sums
the weights using \eqref{eq:poly}. For $2\le n\le4p$,
\texttt{q[n]} is the largest prime factor of $n$.
The function \texttt{H} counts the reduced forms $[a,b,c]$ of
discriminant $-D$, including imprimitive forms. Each class
has a unique reduced representative by \cite[Theorem 2.8]{Cox}
applied after dividing out the content. The conditions
$-a<b\le a\le c$, with $b\ge0$ if $a=c$, give
$D=4ac-b^2\ge3a^2$, which bounds the loop over $a$.
The only reduced forms of weight less than one are
$u[1,0,1]$ and $u[1,1,1]$, with weights $1/2$ and $1/3$,
respectively. Their discriminants are $-4u^2$ and $-3u^2$.
For each $t\in S$, the prime $q_t>304$ divides $D_t$ exactly
once. Since $q_t$ divides neither $3$ nor $4$, either of the
equalities $D_t=4u^2$ and $D_t=3u^2$ would imply
\[
  1=v_{q_t}(D_t)=2v_{q_t}(u),
\]
which is impossible. Thus every form counted by \texttt{H}
has weight one.

\noindent\begin{minipage}{\linewidth}\linespread{0.92}\small
\begin{verbatim}
from math import isqrt
p = 5843
S = [3,4,6,8,10,11,13,14,17,22,27,31,33,35,
     40,43,45,46,49,50,51,52,53,54,55,57,65,73,
     74,75,77,78,79,80,88,95,96,99,102,103,107,108,
     110,112,117,122,123,126,127,128,130,132,144,148,149,151]

q = [0]*(4*p+1)
for r in range(2, 4*p+1):
    if q[r] == 0:
        for n in range(r, 4*p+1, r):
            q[n] = r

def J(r):
    B = isqrt(4*r)
    return {t for t in range(1, B+1) if q[4*r-t*t] > 2*B}

def H(D):
    h = 0
    for a in range(1, isqrt(D//3)+1):
        for b in range(1-a, a+1):
            c, rem = divmod(b*b+D, 4*a)
            if rem == 0 and (a < c or (a == c and b >= 0)):
                h += 1
    return h

assert q[p] == p and len(J(p)) == 118
assert q[5807] == 5807 and len(J(5807)) == 109
assert max(len(J(r)) for r in range(3,p) if q[r] == r) == 109
assert len(S) == len(set(S)) == 56 and set(S) <= J(p)
total = 0
for t in S:
    D = 4*p-t*t
    h = H(D)
    print(t, q[D], h)
    P = (t**10 - 9*p*t**8 + 28*p**2*t**6 - 35*p**3*t**4
         + 15*p**4*t**2 - p**5)
    total += h*P
assert total == -1
print(len(S), total)
\end{verbatim}
\end{minipage}\par\medskip
\noindent
After the triples in \eqref{eq:list}, the program prints
\texttt{56 -1}, giving the size of $S$ and the sum of its weights.
\end{proof}

\begin{proof}[Proof of \eqref{eq:zero}]
Take $\Lset=\Lset_{5843}(S)$. By \hyperref[lem:choice]{Lemma~\ref*{lem:choice}} and
Dirichlet's theorem, $\Lset$ contains infinitely many primes.
For every $N>1$ whose prime divisors all lie in $\Lset$,
\hyperref[prop:criterion]{Propositions~\ref*{prop:criterion}} and~\ref{prop:sum} give
\[
     t_{12}(5843,N)=-2^{\omega(N)}
                     \left(1+\sum_{t\in S}W_t\right)=0.
\]
Since $5843$ is prime and every prime divisor of $N$ exceeds
$23372$, the index is a nonsquare coprime to the level.
This disproves \hyperref[conj:rouse]{Conjecture~\ref*{conj:rouse}} in weight $12$.
\end{proof}

\section{The density of the prime levels}\label{sec:density}

We return briefly to an arbitrary prime $p$. To compute
the density of $\Lset_p(S)$, we must account for relations
among the square classes of $-D_0,\ldots,-D_B$. Let $V_p$ be
the $\F_2$-subspace of $\Q^\times/\Q^{\times2}$ spanned by
these classes, and put $d_p=\dim_{\F_2}V_p$. Addition in $V_p$
corresponds to multiplication of square classes.

\begin{lemma}\label{lem:uniform}
As $\ell$ ranges over the primes greater than $4p$, each
attainable value of the vector
$\bigl(\leg{-D_t}{\ell}\bigr)_{0\le t\le B}$ occurs with
relative natural density $2^{-d_p}$.
\end{lemma}
\begin{proof}
Let $\mathcal Q$ be the set of odd prime divisors of $M$ in
\eqref{eq:modulus}, and put $r=|\mathcal Q|$. Thus
\[
 M=8\prod_{q\in\mathcal Q}q,\qquad
 \varphi(M)=4\prod_{q\in\mathcal Q}(q-1).
\]
Every prime divisor of $M$ is at most $4p$, since
$0<D_t\le4p$ for $0\le t\le B$. Hence every prime $\ell>4p$
lies in a reduced residue class modulo $M$.

\medskip
\noindent\emph{Counting the individual signs.}
We first count the reduced residue classes modulo $M$
giving a prescribed value of the vector
\[
 \left(\leg{-1}{\ell},\leg{2}{\ell},
       \left(\leg{q}{\ell}\right)_{q\in\mathcal Q}\right).
\]
By the supplementary laws of quadratic reciprocity, prescribing
the values of $\leg{-1}{\ell}$ and $\leg{2}{\ell}$ is equivalent
to requiring $\ell\equiv a_0\pmod8$ for a unique
$a_0\in\{1,3,5,7\}$. For each $q\in\mathcal Q$, quadratic reciprocity gives
\[
 \leg{q}{\ell}
 =(-1)^{\frac{q-1}{2}\frac{\ell-1}{2}}\leg{\ell}{q}
 =(-1)^{\frac{q-1}{2}\frac{a_0-1}{2}}\leg{\ell}{q}.
\]
The sign preceding $\leg{\ell}{q}$ is now fixed. To prescribe
$\leg{q}{\ell}=\delta_q$, where $\delta_q\in\{1,-1\}$,
we must therefore choose $\ell\equiv a_q\pmod q$ with
\[
 \leg{a_q}{q}=(-1)^{\frac{q-1}{2}\frac{a_0-1}{2}}\delta_q.
\]
Exactly $(q-1)/2$ of the $q-1$ nonzero classes modulo $q$
satisfy this condition, since each nonzero square modulo $q$
has exactly two square roots.

By the Chinese remainder theorem, the choices modulo the odd
primes are independent, and together with $a_0\bmod8$ they
specify a unique reduced class modulo $M$. Thus the number
of classes for each of the $2^{r+2}$ sign assignments is
\[
 \prod_{q\in\mathcal Q}\frac{q-1}{2}
 =\frac{1}{2^r}\prod_{q\in\mathcal Q}(q-1)
 =\frac{\varphi(M)}{2^{r+2}}.
\]

\medskip
\noindent\emph{Passing to the signs of the discriminants.}
For $0\le t\le B$, every odd prime divisor of $D_t$ belongs
to $\mathcal Q$. By multiplicativity of the Legendre symbol,
\[
 \leg{-D_t}{\ell}
 =\leg{-1}{\ell}\leg{2}{\ell}^{v_2(D_t)}
     \prod_{q\in\mathcal Q}\leg{q}{\ell}^{v_q(D_t)}.
\]
Write each sign as $(-1)^x$ with $x\in\F_2$. In particular, put
\[
 \leg{-1}{\ell}=(-1)^{x_{-1}},\qquad
 \leg{2}{\ell}=(-1)^{x_2},\qquad
 \leg{q}{\ell}=(-1)^{x_q}\quad(q\in\mathcal Q)
\]
and write $\leg{-D_t}{\ell}=(-1)^{y_t}$. Multiplication of
signs adds their exponents modulo $2$, so
\[
 y_t=x_{-1}+v_2(D_t)x_2+
       \sum_{q\in\mathcal Q}v_q(D_t)x_q
       \qquad\text{in }\F_2.
\]
Thus the column vectors $\mathbf x=(x_{-1},x_2,(x_q)_{q\in\mathcal Q})^{\mathsf T}$
and $\mathbf y=(y_0,\ldots,y_B)^{\mathsf T}$ satisfy
$\mathbf y=R\mathbf x$, where the row of $R$ indexed by $t$ is
\[
 R_t=\bigl(1,v_2(D_t),(v_q(D_t))_{q\in\mathcal Q}\bigr)\pmod2.
\]

To compute the rank, write $[a]$ for the square class of
$a\in\Q^\times$. The classes $[-1]$, $[2]$ and $[q]$ for
$q\in\mathcal Q$ are linearly independent over $\F_2$.
Indeed, if a product of distinct elements of $\{-1,2\}\cup\mathcal Q$
is a rational square, it must be positive, so $-1$ cannot occur.
Its valuation at every prime must be even, so no prime can
occur either. The identity
\[
 [-D_t]=[-1]\,[2]^{v_2(D_t)}
             \prod_{q\in\mathcal Q}[q]^{v_q(D_t)}
\]
shows that $R_t$ is the coordinate vector of $[-D_t]$ in
this basis of the span of $[-1]$, $[2]$ and the $[q]$.
Since $[-D_0],\ldots,[-D_B]$ span $V_p$, we obtain
\[
 \operatorname{rank}_{\F_2}R=\dim_{\F_2}V_p=d_p.
\]

\medskip
\noindent\emph{Counting the classes for a given sign vector.}
Fix an attainable vector of signs $\boldsymbol\eta=(\eta_t)_{0\le t\le B}$
and let $\mathbf y$ be its exponent vector, so that
$\eta_t=(-1)^{y_t}$. Since $\boldsymbol\eta$ is attainable,
there exists $\mathbf x_0$ with $R\mathbf x_0=\mathbf y$.
For any $\mathbf x\in\F_2^{r+2}$,
\[
 R\mathbf x=\mathbf y
 \quad\Longleftrightarrow\quad
 R(\mathbf x-\mathbf x_0)=0
 \quad\Longleftrightarrow\quad
 \mathbf x\in\mathbf x_0+\ker R.
\]
By the rank--nullity theorem, $\dim_{\F_2}\ker R=r+2-d_p$.
There are therefore $2^{r+2-d_p}$ choices of $\mathbf x$
giving $\boldsymbol\eta$. Each choice accounts for
$\varphi(M)/2^{r+2}$ reduced residue classes by the first part
of the proof. Hence the set $\mathcal R_{\boldsymbol\eta}$
of reduced residue classes giving $\boldsymbol\eta$ has size
\[
 |\mathcal R_{\boldsymbol\eta}|
 =2^{r+2-d_p}\,\frac{\varphi(M)}{2^{r+2}}
 =\frac{\varphi(M)}{2^{d_p}}.
\]

\medskip
\noindent\emph{Passing to primes.}
Since $p$ is fixed, so is $M$. For a reduced class $a\bmod M$
let $\pi(X;M,a)$ count the primes $\ell\le X$ with
$\ell\equiv a\pmod M$. The prime number theorem for
arithmetic progressions \cite{Dav} gives
\[
 \lim_{X\to\infty}\frac{\pi(X;M,a)}{\pi(X)}
 =\frac{1}{\varphi(M)}.
\]
In particular, every reduced class contains primes $\ell>4p$.
Thus every vector in the image of $R$ occurs, giving exactly
$2^{d_p}$ attainable sign vectors. For the fixed vector
$\boldsymbol\eta$, write
\[
 N_{\boldsymbol\eta}(X)=
 \#\{4p<\ell\le X:\ell\text{ prime},\
       (\varepsilon_\ell(t))_{0\le t\le B}=\boldsymbol\eta\}.
\]
The classes in $\mathcal R_{\boldsymbol\eta}$ are disjoint, so
for $X>4p$ we have
\[
 N_{\boldsymbol\eta}(X)=
 \sum_{a\in\mathcal R_{\boldsymbol\eta}}
 \bigl(\pi(X;M,a)-\pi(4p;M,a)\bigr).
\]
The terms $\pi(4p;M,a)$ are independent of $X$. Dividing by
$\pi(X)$ and taking the limit gives
\[
 \lim_{X\to\infty}\frac{N_{\boldsymbol\eta}(X)}{\pi(X)}
 =\sum_{a\in\mathcal R_{\boldsymbol\eta}}\frac{1}{\varphi(M)}
 =\frac{|\mathcal R_{\boldsymbol\eta}|}{\varphi(M)}
 =2^{-d_p}.\qedhere
\]
\end{proof}

\begin{proposition}\label{prop:rank}
For $p=5843$ one has $d_p=141$.
\end{proposition}
\begin{proof}
By the proof of \hyperref[lem:uniform]{Lemma~\ref*{lem:uniform}}, $d_{5843}$ is the rank of
$R$ over $\F_2$. For $0\le t\le152$, the nonzero entries of
row $t$ occur in the columns
\[
 A_t=\{-1\}\cup
 \{q\text{ prime}:v_q(23372-t^2)\text{ is odd}\}.
\]
The following Python code computes these sets by trial division
and performs Gaussian elimination over $\F_2$.
\begingroup\linespread{0.92}\small
\begin{verbatim}
P = {}
for t in range(153):
    n, A = 23372-t*t, {-1}
    for q in range(2, 153):
        while n % q == 0:
            n //= q
            A ^= {q}
    if n > 1:
        A.add(n)
    while A:
        q = max(A)
        if q not in P:
            P[q] = A
            break
        A ^= P[q]
print(len(P))
\end{verbatim}
\endgroup
Each division by $q$ toggles membership of $q$ in \texttt{A}.
A composite trial divisor cannot divide \texttt{n}, since its
prime factors have already been removed. As $23372<153^2$,
any remaining factor greater than $1$ is prime. Thus
\texttt{A} equals $A_t$ before elimination.

The dictionary \texttt{P} stores one row for each pivot column.
If the largest element $q$ of \texttt{A} is already a pivot,
the symmetric difference with \texttt{P[q]} adds the two rows
over $\F_2$ and cancels column $q$. The largest remaining
column, if any, is strictly smaller. If $q$ is a new pivot,
we store the row. The stored rows span the row space of $R$
and are linearly independent because their pivots are distinct.
The program prints \texttt{141}, so $d_{5843}=141$.
\end{proof}

\begin{proof}[Completion of the proof of Theorem~\ref{thm:main}]
The set $\Lset$ consists of the primes $\ell>23372$ with the
sign vector in \eqref{eq:signs} for $p=5843$ and $S$ as in
\eqref{eq:list}. This vector is attainable by \hyperref[lem:choice]{Lemma~\ref*{lem:choice}}
and Dirichlet's theorem. By \hyperref[lem:uniform]{Lemma~\ref*{lem:uniform}} and \hyperref[prop:rank]{Proposition~\ref*{prop:rank}},
the relative natural density of $\Lset$ is
$2^{-d_{5843}}=2^{-141}$, proving \eqref{eq:density}.
\end{proof}

\section{The traces at level one and on the new subspace}\label{sec:one}

We compute $t_{12}(5843,1)=\tau(5843)$ independently of the
class numbers in \hyperref[sec:finite]{Section~\ref*{sec:finite}}. This determines the
contributions of the old and new subspaces to $t_{12}(5843,\ell)$
for each $\ell\in\Lset$.

\begin{proposition}\label{prop:one}
The identities \eqref{eq:nonzero} and \eqref{eq:new} hold.
\end{proposition}
\begin{proof}
Let $\sigma_j(n)=\sum\limits_{d\mid n}d^j$. The normalized Eisenstein
series of weights $4,6,8$ have expansions
\[
 \begin{aligned}
 E_4&=1+240\sum_{n=1}^{\infty}\sigma_3(n)q^n,\\
 E_6&=1-504\sum_{n=1}^{\infty}\sigma_5(n)q^n,\\
 E_8&=1+480\sum_{n=1}^{\infty}\sigma_7(n)q^n .
 \end{aligned}
\]
The difference $E_4E_8-E_6^2$ has constant term zero and
coefficient of $q$ equal to $1728$. Since $\Delta$ spans
$S_{12}(\SL_2(\Z))$, we have $E_4E_8-E_6^2=1728\Delta$
\cite{Zagier}.
Write $A_j(n)=[q^n]E_j$. Taking the coefficient of $q^p$ for
$p=5843$ gives
\begin{equation}\label{eq:convolution}
 \begin{aligned}
 \tau(p)&=\frac1{1728}\sum_{i=0}^p
       \bigl(A_4(i)A_8(p-i)-A_6(i)A_6(p-i)\bigr)\\
        &=938418147403589098092 .
 \end{aligned}
\end{equation}
Combining \eqref{eq:tau} and \eqref{eq:convolution} gives
\eqref{eq:nonzero}.

Let $\ell\in\Lset$. Since $\ell$ is prime and the space of
weight $12$ cusp forms at level one is spanned by $\Delta$,
the old subspace at level $\ell$ is spanned by $\Delta(z)$
and $\Delta(\ell z)$ \cite{AL}. Their leading terms are $q$
and $q^\ell$, respectively, so they are linearly independent.
As $p\ne\ell$, \eqref{eq:hecke} gives
\[
       T_p\bigl(\Delta(\ell z)\bigr)
            =(T_p\Delta)(\ell z)=\tau(p)\Delta(\ell z).
\]
Thus the old subspace contributes $2\tau(p)$ to $t_{12}(p,\ell)$.
The new subspace is its Hecke-stable orthogonal complement.
Since $t_{12}(p,\ell)=0$ by \eqref{eq:zero}, we obtain
\[
 \Tr\bigl(T_p\mid S_{12}^{\rm new}(\Gamma_0(\ell))\bigr)
    =t_{12}(p,\ell)-2\tau(p)=-2\tau(p).
\]
This proves \eqref{eq:new}.
\end{proof}

We recover $t_k(p,1)$ from $t_k(p,\ell)$ and $t_k(p,\ell')$
by choosing prime levels $\ell$ and $\ell'$ with complementary
elliptic terms in \eqref{eq:trace}.

\begin{proposition}\label{prop:complement}
Let $p$ be a prime, let $k>2$ be even, and let $M$ be as
in \eqref{eq:modulus}. If $\ell,\ell'>4p$ are primes satisfying
$\ell'\equiv-\ell\pmod M$, then
\begin{equation}\label{eq:complement}
             t_k(p,\ell)+t_k(p,\ell')=2t_k(p,1)-2 .
\end{equation}
\end{proposition}
\begin{proof}
We first show that $I_\ell(t)+I_{\ell'}(t)=1$ for every
$0\le t\le B$. Since $8\mid M$, we have
$\ell'\equiv-\ell\pmod8$. In particular, $\ell$ and $\ell'$
lie in opposite classes modulo $4$, and
$\ell'^2\equiv\ell^2\pmod{16}$. The supplementary laws of
quadratic reciprocity therefore give
\[
 \leg{-1}{\ell'}=-\leg{-1}{\ell},
 \qquad
 \leg{2}{\ell'}=\leg{2}{\ell}.
\]

Let $q$ be an odd prime divisor of $M$. By \eqref{eq:modulus},
$q$ divides $D_t$ for some $0\le t\le B$. Hence
$q\le4p<\min\{\ell,\ell'\}$.
Since $\ell'\equiv-\ell\pmod q$, we have
\[
 \leg{\ell'}{q}=\leg{-1}{q}\leg{\ell}{q}
              =(-1)^{(q-1)/2}\leg{\ell}{q}.
\]
On the other hand, $\ell'\equiv-\ell\pmod4$ implies
\[
 \frac{\ell'-1}{2}+1=\frac{\ell'+1}{2}
 \equiv-\frac{\ell-1}{2}\equiv\frac{\ell-1}{2}\pmod2.
\]
Applying quadratic reciprocity first to $q,\ell'$ and then
to $q,\ell$, we obtain
\[
\begin{aligned}
 \leg{q}{\ell'}
 &=(-1)^{\frac{q-1}{2}\frac{\ell'-1}{2}}\leg{\ell'}{q}\\
 &=(-1)^{\frac{q-1}{2}\left(\frac{\ell'-1}{2}+1\right)}
       \leg{\ell}{q}\\
 &=(-1)^{\frac{q-1}{2}\frac{\ell-1}{2}}\leg{\ell}{q}
   =\leg{q}{\ell}.
\end{aligned}
\]

Now fix $0\le t\le B$. Every prime divisor of $D_t$ divides
$M$, and neither $\ell$ nor $\ell'$ divides $D_t$. Hence
\[
\begin{aligned}
 \varepsilon_{\ell'}(t)
 &=\leg{-1}{\ell'}\prod_{q\mid D_t}\leg{q}{\ell'}^{v_q(D_t)}\\
 &=-\leg{-1}{\ell}\prod_{q\mid D_t}\leg{q}{\ell}^{v_q(D_t)}
  =-\varepsilon_\ell(t),
\end{aligned}
\]
where both products run over the distinct prime divisors of
$D_t$, including $2$ when $D_t$ is even. By \eqref{eq:I},
\[
 I_\ell(t)+I_{\ell'}(t)
 =\frac{1+\varepsilon_\ell(t)}2
  +\frac{1+\varepsilon_{\ell'}(t)}2=1.
\]

Since $\omega(\ell)=\omega(\ell')=1$, adding \eqref{eq:trace}
at the two prime levels gives
\[
\begin{aligned}
 \frac{t_k(p,\ell)+t_k(p,\ell')}{2}
 ={}&-2-\frac12\bigl(I_\ell(0)+I_{\ell'}(0)\bigr)
                 H(4p)P_{k-2}(0,p)\\
    &-\sum_{t=1}^B\bigl(I_\ell(t)+I_{\ell'}(t)\bigr)
                  H(D_t)P_{k-2}(t,p)\\
 ={}&-2-\frac12 H(4p)P_{k-2}(0,p)\\
    &-\sum_{t=1}^B H(D_t)P_{k-2}(t,p).
\end{aligned}
\]
At level one, $\omega(1)=0$ and $I_1(t)=1$ for all $t$, so
\eqref{eq:trace} gives
\[
 t_k(p,1)=-1-\frac12 H(4p)P_{k-2}(0,p)
             -\sum_{t=1}^B H(D_t)P_{k-2}(t,p).
\]
In both formulas the term at $t=0$ is
$-\frac12 H(4p)P_{k-2}(0,p)$, and the sums over $1\le t\le B$
coincide. The constant terms differ by $-2-(-1)=-1$. Thus
\[
 \frac{t_k(p,\ell)+t_k(p,\ell')}{2}=t_k(p,1)-1.
\]
Multiplying by $2$ gives \eqref{eq:complement}.
\end{proof}

For example, if $\ell\in\Lset$, then $t_{12}(5843,\ell)=0$.
By \hyperref[prop:complement]{Proposition~\ref*{prop:complement}}, every prime $\ell'>23372$ with
$\ell'\equiv-\ell\pmod M$ satisfies
\[
 t_{12}(5843,\ell')=2t_{12}(5843,1)-2=1876836294807178196182.
\]

For any prime $p$, averaging \eqref{eq:complement} in weight
$12$ over the reduced residue classes modulo $M$ yields
\begin{equation}\label{eq:average}
       \tau(p)=1+\lim_{x\to\infty}\frac{1}{\pi(x)}
                \sum_{\substack{\ell=4p+1\\ \ell\ {\rm prime}}}^{\lfloor x\rfloor}
                           t_{12}(p,\ell).
\end{equation}
\begin{proof}[Proof of \eqref{eq:average}]
Fix $p$ and put $G=(\Z/M\Z)^\times$. For $a\in G$, let
$\pi(x;M,a)$ count the primes $\ell\le x$ with
$\ell\equiv a\pmod M$. Since $M$ is fixed, the prime number
theorem for arithmetic progressions \cite{Dav} gives
\[
 \lim_{x\to\infty}\frac{\pi(x;M,a)}{\pi(x)}
 =\frac{1}{\varphi(M)}.
\]

Fix $a\in G$ and choose a prime $\ell'>4p$ with
$\ell'\equiv-a\pmod M$. For every prime $\ell>4p$ with
$\ell\equiv a\pmod M$, we have $\ell'\equiv-\ell\pmod M$.
By \eqref{eq:complement} and \eqref{eq:tau},
\[
 t_{12}(p,\ell)=2\tau(p)-2-t_{12}(p,\ell').
\]
Write $F(a)$ for this common value of $t_{12}(p,\ell)$. Since
$t_{12}(p,\ell')=F(-a)$, we obtain
\[
 F(a)+F(-a)=2\tau(p)-2\qquad(a\in G).
\]
The map $a\mapsto-a$ permutes the $\varphi(M)$ elements of $G$.
Hence
\[
\begin{aligned}
 \frac{1}{\varphi(M)}\sum_{a\in G}F(a)
 &=\frac{1}{2\varphi(M)}
      \sum_{a\in G}\bigl(F(a)+F(-a)\bigr)\\
 &=\frac{1}{2\varphi(M)}
      \sum_{a\in G}\bigl(2\tau(p)-2\bigr)
 =\tau(p)-1.
\end{aligned}
\]

By \eqref{eq:modulus}, every prime divisor of $M$ is at most
$4p$. Hence every prime $\ell>4p$ belongs to a class in $G$.
For $x>4p$, grouping the primes by their residue classes gives
\[
 \frac{1}{\pi(x)}
 \sum_{\substack{\ell=4p+1\\ \ell\ {\rm prime}}}^{\lfloor x\rfloor}
       t_{12}(p,\ell)
 =\sum_{a\in G} F(a)\,
   \frac{\pi(x;M,a)-\pi(4p;M,a)}{\pi(x)}.
\]
For each $a\in G$, the count $\pi(4p;M,a)$ is independent
of $x$, so the quotient tends to $1/\varphi(M)$.
Since $G$ is finite, we may take the limit term by term to obtain
\[
 \lim_{x\to\infty}\frac{1}{\pi(x)}
 \sum_{\substack{\ell=4p+1\\ \ell\ {\rm prime}}}^{\lfloor x\rfloor}
        t_{12}(p,\ell)
 =\frac{1}{\varphi(M)}\sum_{a\in G}F(a)
 =\tau(p)-1.
\]
This proves \eqref{eq:average}.
\end{proof}

Thus $\tau(p)=0$ if and only if the limiting mean of
$t_{12}(p,\ell)$ in \eqref{eq:average} is $-1$. The equality
$t_{12}(p,\ell)=0$ at individual prime levels does not
determine this mean.

\begin{remark}
Let $k>2$ be even. For any prime $p$, a similar argument gives
\[
 t_k(p,1)=1+\lim_{x\to\infty}\frac{1}{\pi(x)}
 \sum_{\substack{\ell=4p+1\\ \ell\ {\rm prime}}}^{\lfloor x\rfloor}
 t_k(p,\ell).
\]
More generally, let $m$ be a positive nonsquare integer.
Applying the same argument to Popa's formula
\cite[Theorem 3]{Popa} with $n=m$, we obtain
\[
 t_k(m,1)=\frac12\sum_{ad=m}\min\{a,d\}^{k-1}
   +\lim_{x\to\infty}\frac{1}{\pi(x)}
     \sum_{\substack{\ell=4m+1\\ \ell\ {\rm prime}}}^{\lfloor x\rfloor}
       t_k(m,\ell),
\]
where the first sum runs over all ordered pairs of positive
integers $(a,d)$ with $ad=m$.
\end{remark}

\section*{AI Declaration}
The author used ChatGPT (GPT-6.3 Astra Ultra) to find the counterexample.

\begingroup
\raggedright

\endgroup
\end{document}